\documentclass[a4paper,fleqn]{cas-sc}

\def\tsc#1{\csdef{#1}{\textsc{\lowercase{#1}}\xspace}}
\tsc{WGM}
\tsc{QE}

\begin{document}
\let\WriteBookmarks\relax
\def\floatpagepagefraction{1}
\def\textpagefraction{.001}

\shorttitle{}    

\shortauthors{}  

\title [mode = title]{A two-stage algorithm for enumerating complex Golay pairs}  

\tnotemark[1] 

\tnotetext[1]{} 

%

\author[1]{Xu Wang}

\cormark[1]


\ead{003796@nuist.edu.cn}



\affiliation[1]{organization={School of Electronics \& Information Technology, Nanjing University of Information Science and Technology},
            city={Nanjing},
            postcode={210044}, 
            state={Jiangsu},
            country={China}}
\cortext[1]{Corresponding author}

\fntext[1]{}


\begin{abstract}
We present a two-stage algorithm for the exhaustive enumeration of complex Golay pairs. The algorithm first determines the positions of the real and imaginary entries in the sequences and then encodes the sign choices as a system of linear equations over \(\mathbb{F}_2\). Using this method, we enumerate complex Golay pairs of lengths \(n\leq 33\) and \(n=35\). For \(n\leq 28\), our counts agree with previously reported results. For \(n=29,30,31,32,33,\) and \(35\), we report enumerations not previously available: no pairs exist for \(n=29,31,33,\) or \(35\), while there are exactly \(320\) and \(3376\) inequivalent pairs for \(n=30\) and \(n=32\), respectively.
\end{abstract}




\maketitle
\section{Introduction}\label{introduction}
Golay sequences were introduced by \citet{golay1951} to address a problem in infrared multislit spectrometry. Owing to their complementary aperiodic autocorrelation property, Golay sequences have found applications in a variety of areas, including peak-to-average power ratio (PAPR) reduction in orthogonal frequency-division multiplexing (OFDM) systems \citet{Davis1999}, omnidirectional precoding for antenna arrays \citet{Li2021}, surface-wave suppression, and the construction of Hadamard matrices \citet{Turyn1974}. However, the known lengths of binary Golay sequences are restricted to $2^a10^b26^c,\; a,b,c\geq 0$ \citet{Borwein2003}. To obtain sequences of additional lengths, researchers extended the alphabet to \(\{1,i,-1,-i\}\), giving rise to complex Golay pairs.

The study of complex Golay pairs has been closely connected with the development of computational search methods. \citet{Sivaswamy1978} presented the first example of a complex Golay pair of length \(3\). \citet{Frank1980} later gave examples of lengths \(5\) and \(13\), and proposed a construction producing a complex Golay pair of length \(2mn\) from suitable pairs of lengths \(m\) and \(n\). \citet{Davis1999} provided an explicit algebraic normal form for ordered Golay sequences of length \(2^m\). \citet{Craigen2002} conducted a computer search for complex Golay pairs of lengths \(n\leq 19\) and \(n=21\). Craigen also proposed a construction that combines two complex Golay pairs of lengths \(g_1\) and \(g_2\) with a binary Golay pair of length \(g\) to produce a complex Golay pair of length \(gg_1g_2\). As a result, 4-phase GCSs are known to exist for lengths 
\[2^{a+u}3^b5^c11^d13^e,\enspace  where\enspace a,b,c,d,e,u\ge0,\enspace b+c+d+e\le a+2u+1,\enspace u\le c+e\] 

Nevertheless, many complex Golay pairs cannot be explained by this construction. \citet{Li2005} used computer search to find \(1024\) new complex Golay pairs of length \(16\) which is not constructed by the method of \citet{Davis1999}. \citet{Fiedler2006} later explained this phenomenon through the crossover of a class of length-\(8\) complex Golay pairs.

\citet{Fiedler2008a,Fiedler2008b} proposed the viewpoint that complex Golay pairs can be regarded as projections of multidimensional complex Golay arrays. They also introduced the three-stage construction framework for constructing complex Golay pairs. Using this framework, they determined the number of complex Golay pairs of length \(2^m\). \citet{Gibson2010} subsequently applied the three-stage construction using complex Golay sequence seeds of lengths \(3\), \(5\), \(11\), and \(13\). They obtained the number of complex Golay pairs of length
\[
s^c2^m,
\enspace
m\geq 1,\enspace 1\leq c\leq m+1,\enspace
s\in\{3,5,11,13\},
\]
and presented a table of the total number of complex Golay pairs up to length \(26\), based on Fiedler's computations. \citet{Fiedler2013} reported computational methods and results for complex Golay pairs of lengths up to \(28\). More recently, \citet{Bright2021} introduced a SAT+CAS method for enumerating complex Golay pairs and verified the results for lengths \(n\leq 28\).

The existing computational methods of \citet{Li2005,Fiedler2013,Bright2021} begin by enumerating candidates for one sequence and then searching for a compatible second sequence. These methods require the evaluation of trigonometric functions and real-number sums, as well as substantial memory to store candidate sequences for subsequent matching. In this paper, we introduce a fundamentally different approach. Our method first enumerates the real and imaginary supports of a pair of complex sequences and then determines the signs assigned to each position. The real and imaginary supports possess structural properties that can be used to filter candidates efficiently. Furthermore, for a fixed pair of supports, determining the signs can be formulated as a system of linear equations over \(\mathbb{F}_2\). Consequently, the proposed method preserves the structural relationships inherent in complex Golay pairs while decomposing the search into two separate stages.

Using this method, we perform an exhaustive search for complex Golay pairs of lengths \(n\leq 33\) and \(n=35\). Our results for \(n\leq 28\) agree with those previously reported by \citet{Fiedler2013,Bright2021}. To the best of our knowledge, the results for \(n=29,30,31,32,33,\) and \(35\) are new. In particular, our search shows that no complex Golay pairs exist for lengths \(n=29,31,33,\) and \(35\). For lengths \(30\) and \(32\), there are exactly \(320\) and \(3376\) inequivalent complex Golay pairs, respectively.

The result for length \(32\) is consistent with the construction methods developed by \citet{Fiedler2008b}. The result for length \(30\) is of particular interest because this is the first length not covered by the previously known construction theories. Existing constructions generally produce complex Golay pairs from a small collection of Golay and complex Golay sequence seeds. At present, the construction theory accounts for lengths of the form
\[
2^m
\quad\text{and}\quad
s^c2^m,
\qquad
m\geq 1,\quad 1\leq c\leq m+1,\quad
s\in\{3,5,11,13\}.
\]
The search results for length \(30\) provide additional information about complex Golay pairs beyond these construction families. A more general construction theory covering all currently known lengths of complex Golay pairs is proposed in our separate work \citep{Xu2026}.

\section{Preliminary}\label{secton:preliminary}
We begin by introducing the notation used throughout the paper.

\begin{description}
    \item[$\overline{a}$]
    denotes the complex conjugate of \(a\).

    \item[$i$]
    denotes the imaginary unit, where \(i^2=-1\).

    \item[$\&$]
    denotes the bitwise AND operator.

    \item[$\vert$]
    denotes the bitwise OR operator.

    \item[$\neg$]
    denotes the bitwise NOT operator.

    \item[$\oplus$]
    denotes the bitwise exclusive OR (XOR) operator.

    \item[$\#_{\mathrm{re}} A$]
    denotes the number of real elements in a finite collection with elements in \(\{1,-1,i,-i\}\).

    \item[$\#_{\mathrm{im}} A$]
    denotes the number of imaginary elements in a finite collection with elements in \(\{1,-1,i,-i\}\).

    \item[$\mathbb{F}_2=\{0,1\}$]
    denotes the finite field \(\{0,1\}\), with addition and multiplication modulo \(2\).

    \item[$\mathbb{w}(A)$]
    denotes the Hamming weight of a binary vector or integer \(A\), that is, the number of \(1\)s in its binary representation.
\end{description}

We next define the aperiodic autocorrelation function and complex Golay pairs.
\begin{definition}\label{def1}
Let \(A=(a_0,a_1,\ldots,a_{n-1})\) be a sequence of length \(n\). Its aperiodic autocorrelation function is defined by
\begin{equation}
    \mathcal{C}_A(k)
    =
    \sum_{j=0}^{n-1-k} a_j\overline{a_{j+k}},
    \qquad k=0,1,\ldots,n-1.
\end{equation}
\end{definition}

\begin{definition}\label{def2}
Let \(A=(a_0,a_1,\ldots,a_{n-1})\) and
\(B=(b_0,b_1,\ldots,b_{n-1})\) be sequences of length \(n\), with entries in
\(\{1,i,-1,-i\}\). The pair \((A,B)\) is called a complex Golay pair if
\begin{equation}\label{eq2}
    \mathcal{C}_A(k)+\mathcal{C}_B(k)=0,
    \qquad k=1,2,\ldots,n-1.
\end{equation}
\end{definition}

For each \(k=1,\ldots,n-1\), we also define the multiset
\[
S(k)
=
\{a_j\overline{a_{j+k}} : 0\leq j\leq n-1-k\}
\cup
\{b_j\overline{b_{j+k}} : 0\leq j\leq n-1-k\},
\]
where repeated terms are retained with their multiplicities. Thus, \(S(k)\) contains all terms appearing in the left-hand side of \Cref{eq2}, counted with their multiplicities. Every element of \(S(k)\) belongs to \(\{1,i,-1,-i\}\).

\section{A New Notation and Its Properties}\label{sec:new-notation}

\subsection{A Product Property and New Notation}\label{subsec:product-property}

We begin with a lemma relating the sum and product of elements of
\(\{1,-1,i,-i\}\).

\begin{lemma}\label{lem:zero-sum-product}
Let \(A=(a_0,a_1,\ldots,a_{n-1})\) be a sequence with
\(a_k\in\{1,-1,i,-i\}\) for every \(k\). If
\[
\sum_{k=0}^{n-1}a_k=0,
\]
then
\begin{equation}\label{eq:zero-sum-product}
    \prod_{k=0}^{n-1}a_k
    =
    (-1)^{\#_{\mathrm{re}}(A)/2}.
\end{equation}
\end{lemma}

\begin{proof}
Let \(N_1,N_i,N_{-1},N_{-i}\) denote the numbers of occurrences of
\(1,i,-1,-i\), respectively, in \(A\). Since the sum of the entries of
\(A\) is zero, \(N_1=N_{-1}\) and \(N_i=N_{-i}\). Therefore,
\[
\begin{aligned}
\prod_{k=0}^{n-1}a_k
&=1^{N_1}i^{N_i}(-1)^{N_{-1}}(-i)^{N_{-i}}\\
&=(-1)^{N_{-1}}
=(-1)^{\#_{\mathrm{re}}(A)/2}.
\end{aligned}
\]
\end{proof}

We next recall the following product property from \citet[Proposition~19]{Bright2021}.

\begin{proposition}\label{prop:product-property}
Let \((A,B)\) be a complex Golay pair of length \(n\). Then
\begin{equation}\label{eq:product-property}
    a_k a_{n-1-k} b_k b_{n-1-k}\in\{1,-1\},
    \qquad k=0,1,\ldots,n-1.
\end{equation}
\end{proposition}

\begin{proof}
By the definition of a complex Golay pair,
\begin{equation}\label{eq:complementary-sum}
\mathcal{C}_A(k)+\mathcal{C}_B(k)
=
\sum_{j=0}^{n-1-k}
\left(a_j\overline{a_{j+k}}+b_j\overline{b_{j+k}}\right)
=0,
\qquad k=1,\ldots,n-1.
\end{equation}
Each term \(a_j\overline{a_{j+k}}\) and \(b_j\overline{b_{j+k}}\) belongs
to \(\{1,-1,i,-i\}\). Applying \Cref{lem:zero-sum-product} to the terms
in \Cref{eq:complementary-sum} gives
\begin{equation}\label{eq:correlation-product}
\prod_{j=0}^{n-1-k}
a_j\overline{a_{j+k}}b_j\overline{b_{j+k}}
=
(-1)^{\#_{\mathrm{re}}(S(k))/2},
\qquad k=1,\ldots,n-1.
\end{equation}
Reordering the factors yields
\begin{equation}\label{eq:reordered-product}
\begin{aligned}
\prod_{j=0}^{n-1-k}
a_jb_j\overline{a_{n-1-j}}\overline{b_{n-1-j}}
&=
\prod_{j=0}^{n-1-k}
a_jb_j\overline{a_{j+k}}\overline{b_{j+k}}\\
&=
(-1)^{\#_{\mathrm{re}}(S(k))/2},
\qquad k=1,\ldots,n-1.
\end{aligned}
\end{equation}
Comparing the identities for successive values of \(k\) gives
\begin{equation}\label{eq:successive-product}
a_kb_k\overline{a_{n-1-k}}\overline{b_{n-1-k}}
=
(-1)^{
\left(
\#_{\mathrm{re}}(S(n-1-k))
-
\#_{\mathrm{re}}(S(n-k))
\right)/2
},
\qquad k=1,\ldots,n-2.
\end{equation}
The right-hand side belongs to \(\{1,-1\}\). The endpoint cases follow
from \Cref{eq:reordered-product}. Hence \Cref{eq:product-property}
holds.
\end{proof}

The product property determines that
\(a_k a_{n-1-k}b_k b_{n-1-k}\) is either \(1\) or \(-1\), but does not
by itself specify which value occurs. As discussed by \citet{Bright2021},
determining this sign can improve the efficiency of exhaustive searches.
The proof above shows that the sign is determined by
\(\#_{\mathrm{re}}(S(k))\), which in turn depends on the real and
imaginary structure of the sequences.

We therefore represent a sequence
\(A=(a_0,a_1,\ldots,a_{n-1})\) by two binary vectors. 

The first, \(P_A=(P_{A,0},P_{A,1},\ldots,P_{A,n-1})\), records whether each entry is real or imaginary:
\[
P_{A,j}=
\begin{cases}
0, & a_j\in\{1,-1\},\\
1, & a_j\in\{i,-i\}.
\end{cases}
\]

The second, \(Q_A=(Q_{A,0},Q_{A,1},\ldots,Q_{A,n-1})\), records the sign:

\[
Q_{A,j}=
\begin{cases}
0, & a_j\in\{1,i\},\\
1, & a_j\in\{-1,-i\}.
\end{cases}
\]
In another word,
\begin{equation}\label{eq:definitionPQ}
a_j=i^{P_{A,j}}(-1)^{Q_{A,j}}.
\end{equation}
where \(P_{A,j},P_{B,j},Q_{A,j},Q_{B,j}\in\mathbb F_2\).

For example, the sequence
\[
A=(1,1,1,i,-1,1,i,-i,i,1,-1)
\]
is represented by
\[
P_A=(0,0,0,1,0,0,1,1,1,0,0),
\qquad
Q_A=(0,0,0,0,1,0,0,1,0,0,1).
\]

This representation has two useful features. First, a complex Golay pair
can be encoded by four binary vectors, stored in 4 unsigned integers, enabling efficient access to the
data and the use of bitwise operations. Second, the vectors \(P_A\) and
\(P_B\) satisfy structural constraints that can be used to filter
candidates during the search.

The product property in \Cref{prop:product-property} immediately gives
the following parity condition.

\begin{corollary}\label{cor:structure-parity}
Let \((A,B)\) be a complex Golay pair of length \(n\). Then
\begin{equation}\label{eq:structure-parity}
P_{A,k}+P_{A,n-1-k}+P_{B,k}+P_{B,n-1-k}
\equiv 0 \pmod 2,
\qquad k=0,\ldots,n-1.
\end{equation}
Equivalently,
\begin{equation}\label{eq:structure-parity-xor}
P_{A,k}\oplus P_{A,n-1-k}\oplus
P_{B,k}\oplus P_{B,n-1-k}=0.
\end{equation}
\end{corollary}

We can also express the numbers of real and imaginary terms in \(S(k)\)
using the vectors \(P_A\) and \(P_B\).

\begin{proposition}\label{prop:real-imag-counts}
Let \((A,B)\) be a complex Golay pair of length \(n\). For
\(k=0,1,\ldots,n-1\),
\begin{align}
&\#_{\mathrm{re}}(S(k))
=
\sum_{j=0}^{n-1-k}
\neg(P_{A,j}\oplus P_{A,j+k})
+
\sum_{j=0}^{n-1-k}
\neg(P_{B,j}\oplus P_{B,j+k}),
\label{eq:real-count}\\
&\#_{\mathrm{im}}(S(k))
=
\sum_{j=0}^{n-1-k}
(P_{A,j}\oplus P_{A,j+k})
+
\sum_{j=0}^{n-1-k}
(P_{B,j}\oplus P_{B,j+k}),
\label{eq:imag-count}\\
&\#_{\mathrm{re}}(S(k))+\#_{\mathrm{im}}(S(k))
=2(n-k).
\label{eq:total-count}
\end{align}
\end{proposition}

\begin{proof}
For \(a_j,a_{j+k}\in\{1,-1,i,-i\}\), the product
\(a_j\overline{a_{j+k}}\) is real if and only if
\(P_{A,j}=P_{A,j+k}\). Thus,
\[
\#_{\mathrm{re}}(a_j\overline{a_{j+k}})
=
\neg(P_{A,j}\oplus P_{A,j+k}),
\qquad
\#_{\mathrm{im}}(a_j\overline{a_{j+k}})
=
P_{A,j}\oplus P_{A,j+k}.
\]
The same relations hold for \(B\). Summing over the terms in \(S(k)\)
gives \Cref{eq:real-count,eq:imag-count}. Since \(S(k)\) contains
\(2(n-k)\) terms, counted with multiplicity, \Cref{eq:total-count}
follows.
\end{proof}

For efficient computation, we encode the binary vectors \(P_A\) and
\(P_B\) as \(n\)-bit integers, with the bits ordered from left to right:
\[
P_A=P_{A,0}P_{A,1}\cdots P_{A,n-1},
\qquad
P_B=P_{B,0}P_{B,1}\cdots P_{B,n-1}.
\]
For \(k=1,2,\ldots,n-1\), let
\[
M_k=2^{n-k}-1,
\]
so that \(M_k\) has its rightmost \(n-k\) bits set. The operation
\(P_A\mathbin{\&}M_k\) retains the entries
\(P_{A,k},\ldots,P_{A,n-1}\), whereas \(P_A\gg k\) places the entries
\(P_{A,0},\ldots,P_{A,n-k-1}\) in the same rightmost \(n-k\) bit
positions. Consequently, these two quantities align
\(P_{A,j+k}\) with \(P_{A,j}\). Define
\begin{equation}\label{eq:structure-bit-masks}
\begin{aligned}
i_A(k)
&=
(P_A\mathbin{\&}M_k)\oplus(P_A\gg k),\\
r_A(k)
&=
M_k\oplus i_A(k),\\
i_B(k)
&=
(P_B\mathbin{\&}M_k)\oplus(P_B\gg k),\\
r_B(k)
&=
M_k\oplus i_B(k).
\end{aligned}
\end{equation}
Thus, in the rightmost \(n-k\) bit positions, \(i_A(k)\) records
\(P_{A,j+k}\oplus P_{A,j}\), and \(r_A(k)\) records its complement.
The analogous statement holds for \(i_B(k)\) and \(r_B(k)\).

It follows that
\begin{align}
\#_{\mathrm{im}}(S(k))
&=\mathbb{w}(i_A(k))+\mathbb{w}(i_B(k)),
\label{eq:imag-count-popcount}\\
\#_{\mathrm{re}}(S(k))
&=\mathbb{w}(r_A(k))+\mathbb{w}(r_B(k)).
\label{eq:real-count-popcount}
\end{align}

In an implementation, one of these two counts can be computed first;
the other then follows from \Cref{eq:total-count}. The Hamming weights
can be computed using a population-count operation, such as the C++
function \texttt{popcount}.

The structural vectors also determine the sign in
\Cref{eq:product-property}.

\begin{theorem}\label{thm:exact-product-sign}
Let \((A,B)\) be a complex Golay pair of length \(n\). For
\(k=1,\ldots,\lfloor n/2\rfloor\),
\begin{equation}\label{eq:exact-product-sign}
a_kb_ka_{n-1-k}b_{n-1-k}
=
(-1)^{
P_{A,n-1-k}+P_{B,n-1-k}
+
\left(
\#_{\mathrm{re}}(S(n-1-k))
-
\#_{\mathrm{re}}(S(n-k))
\right)/2
}.
\end{equation}
\end{theorem}

\begin{proof}
By \Cref{eq:successive-product},
\[
a_kb_k\overline{a_{n-1-k}}\overline{b_{n-1-k}}
=
(-1)^{
\left(
\#_{\mathrm{re}}(S(n-1-k))
-
\#_{\mathrm{re}}(S(n-k))
\right)/2
}.
\]
The definitions of \(P_{A,j}\) give
\[
\overline{a_j}=(-1)^{P_{A,j}}a_j
\]
Which yields \Cref{eq:exact-product-sign}.
\end{proof}
The definitions of \(P_{A,j}\) and \(Q_{A,j}\) give
\[
a_j=i^{P_{A,j}}(-1)^{Q_{A,j}}
\]
Together with \Cref{eq:structure-parity}, the product can also be expressed using the sign vectors:
\begin{equation}\label{eq:product-sign-vector}
a_kb_ka_{n-1-k}b_{n-1-k}
=
(-1)^{
\left(
P_{A,k}+P_{B,k}+P_{A,n-1-k}+P_{B,n-1-k}
\right)/2+Q_{A,k}+Q_{B,k}+Q_{A,n-1-k}+Q_{B,n-1-k}
}.
\end{equation}
Comparing \Cref{eq:exact-product-sign,eq:product-sign-vector} gives
\begin{align}
Q_{A,k}+Q_{B,k}+Q_{A,n-1-k}+Q_{B,n-1-k}
\equiv\;&
(\#_{\mathrm{re}}(S(n-1-k))
-
\#_{\mathrm{re}}(S(n-k)))/2+P_{A,n-1-k}+P_{B,n-1-k}
\nonumber\\
&+(P_{A,k}+P_{B,k}+P_{A,n-1-k}+P_{B,n-1-k})/2
\pmod 2.
\label{eq:sign-vector-constraint}
\end{align}
Thus, \Cref{eq:sign-vector-constraint} constrains the four corresponding
entries of \(Q_A\) and \(Q_B\) using only \(P_A\) and \(P_B\).

We conclude this section with a constraint on \(P_A\) and \(P_B\) when
the sequence length is divisible by \(4\). The result follows from the
sum-of-squares property for complex Golay pairs given by
\citet[Lemma~16]{Bright2021}.

\begin{lemma}\label{lem:sum-of-squares}
Let \((A,B)\) be a complex Golay pair. Then
\begin{equation}\label{eq:sum-of-squares}
\operatorname{reSum}(A)^2+\operatorname{imSum}(A)^2
+\operatorname{reSum}(B)^2+\operatorname{imSum}(B)^2
=2n,
\end{equation}
where \(\operatorname{reSum}(A)\) and \(\operatorname{imSum}(A)\)
denote the sums of the real and imaginary components of \(A\),
respectively, and similarly for \(B\).
\end{lemma}

\begin{corollary}\label{cor:even-structure-weight}
Let \((A,B)\) be a complex Golay pair of length \(n\), where \(4\mid n\).
Then
\begin{equation}\label{eq:even-structure-weight}
\sum_{j=0}^{n-1}P_{A,j}
\equiv
\sum_{j=0}^{n-1}P_{B,j}
\equiv 0 \pmod 2.
\end{equation}
\end{corollary}

\begin{proof}
Suppose that \(\sum_{j=0}^{n-1}P_{A,j}\) is odd. Then \(A\) has an odd
number of real entries and an odd number of imaginary entries. Since
each real entry contributes \(1\) or \(-1\) to
\(\operatorname{reSum}(A)\), and each imaginary entry contributes
\(1\) or \(-1\) to \(\operatorname{imSum}(A)\), both sums are odd.
The same argument applies to \(B\) if
\(\sum_{j=0}^{n-1}P_{B,j}\) is odd.

Every odd integer has square congruent to \(1\pmod 8\). Thus, if either
sum of \(P\)-entries is odd, the left-hand side of
\Cref{eq:sum-of-squares} is congruent to \(2\) or \(4\pmod 8\), whereas
\(2n\equiv 0\pmod 8\) because \(4\mid n\). This is a contradiction.
Therefore, both sums in \Cref{eq:even-structure-weight} are even.
\end{proof}

\subsection{Pairwise Parity Property}\label{subsec:pairwise-parity}

The following property provides an efficient filter for candidate pairs
\((P_A,P_B)\). Consider the \(k\)-th and \((n-k)\)-th instances of
\Cref{eq:correlation-product}. Their left-hand sides are equal. For
example, when \(k=1\), the left-hand side corresponding to \(k=1\) is
\(
a_0b_0\overline{a_{n-1}}\overline{b_{n-1}},
\)
whereas the left-hand side corresponding to \(k=n-1\) is
\[
\prod_{j=0}^{n-2}
a_jb_j\overline{a_{j+1}}\overline{b_{j+1}}
=
a_0b_0\overline{a_{n-1}}\overline{b_{n-1}}.
\]
This equality implies a congruence modulo \(2\) for the numbers of real
terms in \(S(k)\).

\begin{theorem}\label{thm:pairwise-parity}
Let \((A,B)\) be a complex Golay pair of length \(n\). Then
\begin{equation}\label{eq:pairwise-parity}
\frac{\#_{\mathrm{re}}(S(k))}{2}
\equiv
\frac{\#_{\mathrm{re}}(S(n-k))}{2}
\pmod 2,
\qquad
k=1,2,\ldots,
\left\lfloor\frac{n-1}{2}\right\rfloor.
\end{equation}
\end{theorem}

\begin{proof}
For \(j=0,1,\ldots,n-1\), define
\[
T_j
=
a_jb_j\overline{a_{n-1-j}}\overline{b_{n-1-j}}.
\]
Since \(T_{n-1-j}=\overline{T_j}\), we have
\[
T_jT_{n-1-j}=1.
\]

For \(1\leq k\leq \lfloor (n-1)/2\rfloor\), pairing the factors with
indices \(j\) and \(n-1-j\) gives
\begin{equation}\label{eq:paired-product}
\prod_{j=0}^{n-1-k}T_j
=
\prod_{j=0}^{k-1}T_j.
\end{equation}
On the other hand, \Cref{eq:reordered-product} gives
\[
\prod_{j=0}^{n-1-k}T_j
=
(-1)^{\#_{\mathrm{re}}(S(k))/2},
\]
while applying the same identity with \(n-k\) in place of \(k\) gives
\[
\prod_{j=0}^{k-1}T_j
=
(-1)^{\#_{\mathrm{re}}(S(n-k))/2}.
\]
Combining these equalities yields
\[
(-1)^{\#_{\mathrm{re}}(S(k))/2}
=
(-1)^{\#_{\mathrm{re}}(S(n-k))/2},
\]
which is equivalent to \Cref{eq:pairwise-parity}.
\end{proof}

The congruence in \Cref{eq:pairwise-parity} can be evaluated using only
the structure vectors \(P_A\) and \(P_B\), because
\(\#_{\mathrm{re}}(S(k))\) is determined by
\Cref{eq:real-count}. Therefore, it provides an additional filtering
condition when enumerating candidate pairs \((P_A,P_B)\). In addition, with \Cref{eq:total-count}, we have
\begin{equation}\label{eq:pairwise-parity-im}
\frac{\#_{\mathrm{im}}(S(k))}{2}
\equiv
\frac{\#_{\mathrm{im}}(S(n-k))}{2}+n
\pmod 2,
\qquad
k=1,2,\ldots,
\left\lfloor\frac{n-1}{2}\right\rfloor.
\end{equation}
\subsection{A System of Equations over \(\mathbb{F}_2\)}
\label{subsec:system-f2}

The binary vectors \(P_A\) and \(Q_A\) provide a convenient
representation of the entries of \(A\). More precisely, for every
\(j\),
\[
a_j=i^{P_{A,j}}(-1)^{Q_{A,j}},
\qquad
b_j=i^{P_{B,j}}(-1)^{Q_{B,j}}.
\]
Thus, for \(a_j\overline{a_k}\), the bit
\(P_{A,j}\oplus P_{A,k}\) determines whether the product is real or
imaginary. If the product is real, we encode \(1\) and \(-1\) by \(0\)
and \(1\), respectively. If the product is imaginary, we encode \(i\)
and \(-i\) by \(0\) and \(1\), respectively. It follows that
\begin{equation}\label{eq:product-binary-encoding}
a_j\overline{a_k}
=
\begin{cases}
(P_{A,j}\oplus P_{A,k})
\mathbin{\&}
(Q_{A,j}\oplus Q_{A,k}\oplus P_{A,k}),
& P_{A,j}\ne P_{A,k},\\[2mm]
\neg(P_{A,j}\oplus P_{A,k})
\mathbin{\&}
(Q_{A,j}\oplus Q_{A,k}),
& P_{A,j}=P_{A,k}.
\end{cases}
\end{equation}
In the first case, the expression gives the sign bit of an imaginary
product; in the second case, it gives the sign bit of a real product.

We can now characterize complex Golay pairs in terms of their four
binary vectors.

\begin{theorem}\label{thm:binary-characterization}
Let \(A\) and \(B\) be sequences represented by
\(P_A,Q_A,P_B,Q_B\). Then \((A,B)\) is a complex Golay pair if and only
if, for every \(k=1,\ldots,n-1\),
\begin{align}
&\sum_{j=0}^{n-1-k}
\Big[
(P_{A,j}\oplus P_{A,j+k})
\mathbin{\&}
(Q_{A,j}\oplus Q_{A,j+k}\oplus P_{A,j+k})
\nonumber\\
&\hspace{35mm}+
(P_{B,j}\oplus P_{B,j+k})
\mathbin{\&}
(Q_{B,j}\oplus Q_{B,j+k}\oplus P_{B,j+k})
\Big]
=
\frac{\#_{\mathrm{im}}(S(k))}{2},
\label{eq:binary-imaginary-condition}\\
&\sum_{j=0}^{n-1-k}
\Big[
\neg(P_{A,j}\oplus P_{A,j+k})
\mathbin{\&}
(Q_{A,j}\oplus Q_{A,j+k})
\nonumber\\
&\hspace{35mm}+
\neg(P_{B,j}\oplus P_{B,j+k})
\mathbin{\&}
(Q_{B,j}\oplus Q_{B,j+k})
\Big]
=
\frac{\#_{\mathrm{re}}(S(k))}{2}.
\label{eq:binary-real-condition}
\end{align}
\end{theorem}

\begin{proof}
By the definition of a complex Golay pair,
\begin{equation}\label{eq:binary-proof-golay-condition}
\mathcal{C}_A(k)+\mathcal{C}_B(k)
=
\sum_{j=0}^{n-1-k}
\left(
a_j\overline{a_{j+k}}
+
b_j\overline{b_{j+k}}
\right)
=0,
\qquad k=1,\ldots,n-1.
\end{equation}

For a fixed \(k\), all terms in
\Cref{eq:binary-proof-golay-condition} belong to
\(\{1,-1,i,-i\}\). Since their sum is zero, the number of \(1\)'s equals
the number of \(-1\)'s, and the number of \(i\)'s equals the number of
\(-i\)'s. Consequently,
\[
\#_1=\#_{-1}
=\frac{\#_{\mathrm{re}}(S(k))}{2},
\qquad
\#_i=\#_{-i}
=\frac{\#_{\mathrm{im}}(S(k))}{2}.
\]
By \Cref{eq:product-binary-encoding}, the number of \(-i\) terms is the
left-hand side of \Cref{eq:binary-imaginary-condition}, and the number
of \(-1\) terms is the left-hand side of
\Cref{eq:binary-real-condition}. Therefore,
\Cref{eq:binary-imaginary-condition,eq:binary-real-condition} are
equivalent to the complex Golay condition.
\end{proof}

Using the masks \(i_A(k)\), \(r_A(k)\), \(i_B(k)\), and \(r_B(k)\)
defined in \Cref{eq:structure-bit-masks}, the conditions in
\Cref{thm:binary-characterization} can be evaluated using bitwise
operations. The rightmost \(n-k\) bits align the entries with indices
\(j+k\) and \(j\). Hence,
\begin{align}
&\mathbb{w}\left(
i_A(k)\mathbin{\&}
\bigl((Q_A\gg k)\oplus Q_A\oplus P_A\bigr)
\right)
+
\mathbb{w}\left(
i_B(k)\mathbin{\&}
\bigl((Q_B\gg k)\oplus Q_B\oplus P_B\bigr)
\right)
=
\frac{\#_{\mathrm{im}}(S(k))}{2},
\label{eq:bitwise-imaginary-condition}\\
&\mathbb{w}\left(
r_A(k)\mathbin{\&}
\bigl((Q_A\gg k)\oplus Q_A\bigr)
\right)
+
\mathbb{w}\left(
r_B(k)\mathbin{\&}
\bigl((Q_B\gg k)\oplus Q_B\bigr)
\right)
=
\frac{\#_{\mathrm{re}}(S(k))}{2},
\label{eq:bitwise-real-condition}
\end{align}
for \(k=1,2,\ldots,n-1\).

Because, for binary values \(x,y\),
\[
x\mathbin{\&}y=xy,
\qquad
x\oplus y\equiv x+y\pmod 2,
\]
the conditions in \Cref{thm:binary-characterization} can be converted
into linear equations over \(\mathbb{F}_2\).

\begin{corollary}\label{cor:f2-linear-system}
Let \((A,B)\) be a complex Golay pair. For every
\(k=1,\ldots,n-1\),
\begin{align}
&\sum_{j=0}^{n-1-k}
\Big[
(P_{A,j}\oplus P_{A,j+k})(Q_{A,j}+Q_{A,j+k})
+
(P_{B,j}\oplus P_{B,j+k})(Q_{B,j}+Q_{B,j+k})
\Big]
\nonumber\\
&\quad\equiv
\frac{\#_{\mathrm{im}}(S(k))}{2}
+
\sum_{j=0}^{n-1-k}
\Big[
(P_{A,j}\oplus P_{A,j+k})P_{A,j+k}
+
(P_{B,j}\oplus P_{B,j+k})P_{B,j+k}
\Big]
\pmod 2,
\label{eq:f2-imaginary-system}\\
&\sum_{j=0}^{n-1-k}
\Big[
\neg(P_{A,j}\oplus P_{A,j+k})(Q_{A,j}+Q_{A,j+k})
+
\neg(P_{B,j}\oplus P_{B,j+k})(Q_{B,j}+Q_{B,j+k})
\Big]
\nonumber\\
&\quad\equiv
\frac{\#_{\mathrm{re}}(S(k))}{2}
\pmod 2.
\label{eq:f2-real-system}
\end{align}
\end{corollary}

Thus, after \(P_A\) and \(P_B\) have been fixed, the equations in
\Cref{cor:f2-linear-system} form a linear system over \(\mathbb{F}_2\)
whose unknowns are the \(2n\) entries of \(Q_A\) and \(Q_B\). There are
\(2n-2\) equations, consisting of one imaginary-part equation and one
real-part equation for each \(k=1,\ldots,n-1\).

For implementation, let \(c_A^{\mathrm{im}}(k)\) and
\(c_B^{\mathrm{im}}(k)\) be the \(n\)-bit coefficient masks of the
unknowns in \Cref{eq:f2-imaginary-system}, and let
\(c_A^{\mathrm{re}}(k)\) and \(c_B^{\mathrm{re}}(k)\) be the
corresponding masks for \Cref{eq:f2-real-system}. Under the convention
that bit \(j\) represents the variable with index \(j\), these masks are
\begin{align}
c_A^{\mathrm{im}}(k)
&=
i_A(k)\oplus(i_A(k)\ll k),
&
c_B^{\mathrm{im}}(k)
&=
i_B(k)\oplus(i_B(k)\ll k),
\label{eq:imaginary-coefficient-masks}\\
c_A^{\mathrm{re}}(k)
&=
r_A(k)\oplus(r_A(k)\ll k),
&
c_B^{\mathrm{re}}(k)
&=
r_B(k)\oplus(r_B(k)\ll k).
\label{eq:real-coefficient-masks}
\end{align}
The masks are truncated to \(n\) bits after the shift.

The corresponding constant terms are
\begin{align}
c_t^{\mathrm{im}}(k)
&\equiv
\frac{\#_{\mathrm{im}}(S(k))}{2}
+
\mathbb{w}\bigl(i_A(k)\mathbin{\&}P_A\bigr)
+
\mathbb{w}\bigl(i_B(k)\mathbin{\&}P_B\bigr)
\pmod 2,
\label{eq:imaginary-constant-term}\\
c_t^{\mathrm{re}}(k)
&\equiv
\frac{\#_{\mathrm{re}}(S(k))}{2}
\pmod 2.
\label{eq:real-constant-term}
\end{align}

The \(2n-2\) equations can now be indexed by
\(r=1,\ldots,2n-2\). For \(k=1,\ldots,n-1\), define
\[
\begin{aligned}
c_A(2k-1)&=c_A^{\mathrm{im}}(k),&
c_B(2k-1)&=c_B^{\mathrm{im}}(k),&
c_t(2k-1)&=c_t^{\mathrm{im}}(k),\\
c_A(2k)&=c_A^{\mathrm{re}}(k),&
c_B(2k)&=c_B^{\mathrm{re}}(k),&
c_t(2k)&=c_t^{\mathrm{re}}(k).
\end{aligned}
\]
Each equation can be stored as a \((2n+1)\)-bit integer:
\begin{equation}\label{eq:packed-f2-equation}
E(r)
=
\bigl(c_A(r)\ll(n+1)\bigr)
\mathbin{\vert}
\bigl(c_B(r)\ll1\bigr)
\mathbin{\vert}
c_t(r).
\end{equation}
The first \(n\) coefficient bits encode the variables in \(Q_A\), the
next \(n\) coefficient bits encode the variables in \(Q_B\), and the
last bit is the constant term. Gaussian elimination over
\(\mathbb{F}_2\) can then be implemented using bitwise XOR operations.

This system has two applications. First, for a candidate pair
\((P_A,P_B)\), inconsistency of the system immediately rules out that
candidate. Second, solving the system produces all possible pairs
\((Q_A,Q_B)\) compatible with the fixed structural vectors. Each
solution can then be verified using
\Cref{thm:binary-characterization}.

\subsection{Equivalence Operations}

An equivalence operation on complex Golay pair is a
transformation that preserves the complex Golay property. The following
five operations are known to preserve this property.

\begin{proposition}\label{prop:equivalence-operations}
\cite{Craigen2002,Bright2021}
Let \((A,B)\) be a complex Golay pair of length \(n\),
where
\[
A=(a_0,a_1,\ldots,a_{n-1}),
\qquad
B=(b_0,b_1,\ldots,b_{n-1}).
\]
Each of the following operations produces another pair of complex
Golay sequences:
\begin{enumerate}
    \item[\textup{E1.}] \textbf{Sequence interchange:}
    interchange \(A\) and \(B\).

    \item[\textup{E2.}] \textbf{Sequence scaling:}
    multiply either sequence by \(i\).

    \item[\textup{E3.}] \textbf{Positional scaling:}
    replace \(A\) and \(B\) by
    \[
    (a_0,ia_1,i^2a_2,\ldots,i^{n-1}a_{n-1})
    \quad\text{and}\quad
    (b_0,ib_1,i^2b_2,\ldots,i^{n-1}b_{n-1}),
    \]
    respectively.

    \item[\textup{E4.}] \textbf{Conjugate reversal of one sequence:}
    replace either sequence, for example \(A\), by
    \[
    (\overline{a_{n-1}},\ldots,\overline{a_1},\overline{a_0}).
    \]

    \item[\textup{E5.}] \textbf{Common reversal:}
    replace \(A\) and \(B\) by
    \[
    (a_{n-1},\ldots,a_1,a_0)
    \quad\text{and}\quad
    (b_{n-1},\ldots,b_1,b_0),
    \]
    respectively.
\end{enumerate}
\end{proposition}

Other equivalence operations can be expressed as compositions of the
operations in \Cref{prop:equivalence-operations}. In an exhaustive
search, these operations can be used to reduce the search space. We next
describe normalizations of the parameters \(P\) and \(Q\), treating odd
and even lengths separately.

\begin{corollary}\label{cor:odd-length-normalization}
Every complex Golay pair of odd length \(n\) is equivalent to a pair satisfying:
\begin{enumerate}
    \item
    \(P_{A,0}=Q_{A,0}=P_{B,0}=Q_{B,0}=0\), and
    \(P_{A,1}=Q_{A,1}=0\).

    \item
    Let \(k\) be the first index in \(1\le k < (n-1)/2\) such that
    \[
    P_{A,k}\oplus P_{A,n-1-k}
    \neq P_{A,0}\oplus P_{A,n-1}.
    \]
    If such an index exists, then \(P_{A,k}=P_{B,k}=0\).
    Otherwise, if
    \[
    P_{A,k}\oplus P_{A,n-1-k}
    =P_{A,0}\oplus P_{A,n-1}=1
    \qquad
    \text{for all }1\le k< (n-1)/2,
    \]
    then \(P_{A,(n-1)/2}=P_{B,(n-1)/2}=0\).

    \item
    If \(k\) is the first index in \(1\le k\le n-1\) such that
    \(P_{A,k}\neq P_{B,k}\), then \(P_{A,k}=0\).

    \item
    If \(k\) is the first index in \(1\le k\le n-1\) such that
    \(P_{B,k}=1\), then \(Q_{B,k}=0\).
\end{enumerate}
\end{corollary}

\begin{proof}
Use the equivalence operations of \Cref{prop:equivalence-operations}.
First normalize the entries at index \(0\) by scaling \(A\) and \(B\),
and normalize \(A_1\) by positional scaling. Thus
\[
P_{A,0}=Q_{A,0}=P_{B,0}=Q_{B,0}=0,
\qquad
P_{A,1}=Q_{A,1}=0.
\]
We normalize the remaining conditions in order.

For condition~2, let \(k\) be the first index, with
\(1\le k<(n-1)/2\), at which
\[
P_{A,k}\oplus P_{A,n-1-k}
\ne P_{A,0}\oplus P_{A,n-1}.
\]
By \Cref{cor:structure-parity}, 
\[
P_{A,k}\oplus P_{A,n-1-k}=
P_{B,k}\oplus P_{B,n-1-k}
\]
 \(k\) is also the first index such that
\[
P_{B,k}\oplus P_{B,n-1-k}
\ne P_{B,0}\oplus P_{B,n-1}.
\]

We consider the two possible values of the endpoint bits.
If \(P_{A,n-1}=P_{B,n-1}=0\), then
\(P_{A,0}\oplus P_{A,n-1}=0\). At the first such \(k\), the two
\(P_A\)-bits differ. If necessary, conjugate-reverse \(A\) so that
\(P_{A,k}=0\).
This operation preserves \(P_{A,0}=0\). The same argument goes to B. 
If \(k>1\), then the normalizations at index \(1\) give
\(P_{A,1}=P_{A,n-2}=0\). If conjugate reversal has changed
\(Q_{A,n-2}\), positional scaling by \(-1\) restores
\(Q_{A,n-2}=0\) and does not change \(P_{A,k}\). If \(k=1\), the
desired bit is already \(P_{A,1}=0\), and the differing pair gives
\(P_{A,n-2}=1\). 

If \(P_{A,n-1}=P_{B,n-1}=1\), then
\(P_{A,0}\oplus P_{A,n-1}=1\). At the first such \(k\), the two
\(P_A\)-bits are equal. Conjugate-reverse \(A\), and scale it by
\(i\) or \(-i\) to restore \(A_0=1\). The resulting bits satisfy
\(P_{A,k}=P_{A,n-1-k}=0\). The same argument goes to B. If \(k>1\), then
\(P_{A,1}=0\) and \(P_{A,n-2}=1\). Restore \(Q_{A,1}=0\), if needed,
by positional scaling by \(-1\), which leaves \(P_{A,k}\) unchanged.
If \(k=1\), the resulting bits are
\(P_{A,1}=P_{A,n-2}=0\). 

If there is no such \(k\), the paired XOR has the endpoint value at
every index \(1\le k<(n-1)/2\). In the case where this value is \(1\),
the midpoint bit is normalized to zero by conjugate reversal, followed
by scaling by \(i\) or \(-i\) if needed to restore \(A_0=1\). The parity
relation gives the same normalization for \(B\). This gives the
midpoint clause of condition~2.

For condition~3, let \(k\) be the first index such that
\(P_{A,k}\ne P_{B,k}\). If \(k=1\), then \(P_{A,1}=0\) by the initial
normalization. If \(k>1\), the two sequences agree at index \(1\), so
\(P_{A,1}=P_{B,1}=0\). Interchange \(A\) and \(B\), if necessary, to
make \(P_{A,k}=0\). If this interchange changes \(Q_{A,1}\), positional
scaling by \(-1\) restores \(Q_{A,1}=0\) without changing \(P_{A,k}\).

Finally, let \(k\) be the first index such that \(P_{B,k}=1\).
Reverse both sequences and then conjugate reverse both sequences changes only the signs of their imaginary components while leaving all \(P\)-bits unchanged, it preserves all the previous normalization.
\end{proof}

\begin{corollary}\label{cor:even-length-normalization}
Every complex Golay pair $(A,B)$ of even length $n$ is equivalent to a
pair satisfying:
\begin{enumerate}[label=\arabic*.,leftmargin=*,itemsep=2pt,topsep=2pt]
    \item
    $P_{A,0}=Q_{A,0}=P_{B,0}=Q_{B,0}=0$.

    \item
    $P_{A,n-1}=Q_{A,n-1}=P_{B,n-1}=0$ and $Q_{B,n-1}=1$.

    \item
    \begin{enumerate}[label=3.\arabic*,leftmargin=*,itemsep=1pt,topsep=1pt]
    \item
    If $k$ is the first index, $1\leq k\leq n/2-1$, such that
    \(P_{A,k}\neq P_{A,n-1-k}\), 
    then\(P_{A,k}=P_{B,k}=0.\)
    \item
    If
    \(
    P_{A,k}=P_{A,n-1-k}\) for all $1\leq k\leq n/2-1$, 
    then:
    \begin{enumerate}[label=(3.2.\arabic*),leftmargin=*,itemsep=1pt,topsep=1pt]
        \item If $k$ is the first index such that
        \[
        \begin{cases}
        Q_{A,k}\neq Q_{A,n-1-k},&P_{A,k}=0,\\
        Q_{A,k}\neq -Q_{A,n-1-k},&P_{A,k}=1,
        \end{cases}
        \]
        then $Q_{A,k}=0$.

        \item If $k$ is the first index such that
        \[
        \begin{cases}
        Q_{B,k}\neq -Q_{B,n-1-k},&P_{B,k}=0,\\
        Q_{B,k}\neq Q_{B,n-1-k},&P_{B,k}=1,
        \end{cases}
        \]
        then $Q_{B,k}=0$.

        \item If $k$ is the first index such that
        \[
        Q_{A,k}\neq Q_{A,n-1-k}
        \quad\text{or}\quad
        Q_{B,k}\neq -Q_{B,n-1-k},
        \]
        then $Q_{A,k}=0$  or  $Q_{B,k}=0$.
    \end{enumerate}
    \item
    If, in addition to 3.2, $P_{A,k}=P_{B,k}$ for all $1\leq k\leq n-1$, then:
    \begin{enumerate}[label=(3.3.\arabic*),leftmargin=*,itemsep=1pt,topsep=1pt]
        \item If $k$ is the first index such that
        \[
        \begin{cases}
        Q_{A,k}\neq -Q_{B,n-1-k}
        \; \text{or} \;
        Q_{B,k}\neq Q_{A,n-1-k},& k\text{ even},\\
        Q_{A,k}\neq Q_{B,n-1-k}
        \; \text{or} \;
        Q_{B,k}\neq -Q_{A,n-1-k},& k\text{ odd},
        \end{cases}
        \]
        then $Q_{A,k}=0$.

        \item If $k$ is the first index such that one of the following
        conditions holds,
   \[
    \begin{cases}
    Q_{A,k}\neq -Q_{B,n-1-k}
    \; \text{or} \;
    Q_{B,k}\neq Q_{A,n-1-k},
        &k\text{ even and }P_{A,k}=0,\\
    Q_{A,k}\neq Q_{B,n-1-k}
    \; \text{or} \;
    Q_{B,k}\neq -Q_{A,n-1-k},
        &k\text{ odd and }P_{A,k}=0,\\
    Q_{A,k}\neq Q_{B,n-1-k}
    \; \text{or} \;
    Q_{B,k}\neq -Q_{A,n-1-k},
        &k\text{ even and }P_{A,k}=1,\\
    Q_{A,k}\neq -Q_{B,n-1-k}
    \; \text{or} \;
    Q_{B,k}\neq Q_{A,n-1-k},
        &k\text{ odd and }P_{A,k}=1,
    \end{cases}
    \]
        then $Q_{A,k}=0$.
    \end{enumerate}
    \end{enumerate}
    \item
    \begin{enumerate}[label=4.\arabic*,leftmargin=*,itemsep=1pt,topsep=1pt]
    \item 
    If $k$ is the first index, $1\leq k\leq n-1$, such that \(P_{A,k}\neq P_{B,k}\),   
    then $P_{A,k}=0$.
    \item 
    If $P_{A,k}=P_{B,k}$ for all $1\leq k\leq n-1$, then:
    \begin{enumerate}[label=(4.2.\arabic*),leftmargin=*,itemsep=1pt,topsep=1pt]
        \item If $k$ is the first index such that
        \[
        \begin{cases}
        Q_{A,k}\neq -Q_{B,k},&k\text{ even},\\
        Q_{A,k}\neq Q_{B,k},&k\text{ odd},
        \end{cases}
        \]
        then $Q_{A,k}=0$.

        \item If $k$ is the first index such that one of the following
        conditions holds,
        \[
        \begin{cases}
        Q_{A,k}\neq -Q_{B,k},&k\text{ even},\ P_{A,k}=0,\\
        Q_{A,k}\neq Q_{B,k},&k\text{ odd},\ P_{A,k}=0,\\
        Q_{A,k}\neq Q_{B,k},&k\text{ even},\ P_{A,k}=1,\\
        Q_{A,k}\neq -Q_{B,k},&k\text{ odd},\ P_{A,k}=1,
        \end{cases}
        \]
        then $Q_{A,k}=0$.
    \end{enumerate}
    \end{enumerate}
    \item
    If $k$ is the first index such that $P_{B,k}=1$, then $Q_{B,k}=0$.
\end{enumerate}
\end{corollary}

\begin{proof}
Use the equivalence operations of \Cref{prop:equivalence-operations}.
First normalize the entries at index \(0\) by scaling \(A\) and \(B\) independently until $a_0=b_0=1$.Thus
\[
P_{A,0}=Q_{A,0}=P_{B,0}=Q_{B,0}=0.
\]
Next, use positional scaling, if necessary, so that $a_{n-1}=1$. The Golay
relation at shift $n-1$ gives
\[
a_0\overline{a_{n-1}}+
b_0\overline{b_{n-1}}=0.
\]
Since $a_0=b_0=a_{n-1}=1$, we obtain $b_{n-1}=-1$. Therefore
\[
P_{A,n-1}=Q_{A,n-1}=P_{B,n-1}=0,
\qquad Q_{B,n-1}=1.
\]
This proves conditions~1 and~2.

We normalize the remaining conditions in order. Suppose first that $k$ is
the first index, $1\leq k\leq n/2-1$, such that
\[
P_{A,k}\neq P_{A,n-1-k}.
\]
By \Cref{cor:structure-parity},
\[
P_{A,k}\oplus P_{A,n-1-k}
=
P_{B,k}\oplus P_{B,n-1-k},
\]
so the paired $P$-bits of $B$ are different as well. Applying conjugate reversal will normalize $P_{A,k}=P_{B,k}=0$. $a_0$ and $a_{n-1}$ will remain unchanged, and scaling B by -1 and normalize $b_0$ and $b_{n-1}$. This proves condition~3.1.

Now suppose that \(P_{A,k}=P_{A,n-1-k}\) for all $1\leq k\leq n/2-1$, 
by \Cref{cor:structure-parity},
\[
P_{B,k}=P_{B,n-1-k}
\qquad
for\; all\; 1\leq k\leq n/2-1.
\]
For condition~3.2.1, apply conjugate reversal to $A$.
For condition~3.2.2, apply conjugate reversal to $B$ and then scale $B$ by -1.  For condition~3.2.3, reverse both sequences and scale $B$ by -1. The claimed normalization will be done while keeping condition 1 and 2.

For the first claim in 3.3, we can apply positional scaling A,B by -1, then scale A by -1, reverse both A,B and swap A,B. After these transformations, we get $A1=(-b_{n-1}, b_{n-2},-b_{n-3},b_{n-4},...,-b_1,b_0)$, $B1=(a_{n-1}, -a_{n-2},a_{n-3},-a_{n-4},...,a_1,-a_0)$. A1,B1 is the normalized sequence of A,B. For the second claim in 3.3,  we can apply positional to A,B by -1, then scale A by -1, conjugate reverse A and B, then swap A,B.

Assume in addition that $P_A=P_B$. For condition~3.3.1, apply positional scaling by -1, scale A by -1, reverse both A,B and swap A,B. We obtain \[A1=(-b_{n-1}, b_{n-2},-b_{n-3},b_{n-4},...,-b_1,b_0),\; B1=(a_{n-1}, -a_{n-2},a_{n-3},-a_{n-4},...,a_1,-a_0).\]
Similarly, For condition~3.3.2, apply positional scaling by -1, scale A by -1, conjugate reverse both A,B and swap A,B. We obtain \[A1=(-\overline{b_{n-1}}, \overline{b_{n-2}},-\overline{b_{n-3}},\overline{b_{n-4}},...,-\overline{b_1},\overline{b_0}),\; B1=(\overline{a_{n-1}}, -\overline{a_{n-2}},\overline{a_{n-3}},-\overline{a_{n-4}},...,\overline{a_1},-\overline{a_0}).\]
It's easy to verify that A1 and B1 is the normalized sequence and keeps all the previous normalization.

For condition~4.1, let $k$ be the first index such that\(
P_{A,k}\neq P_{B,k}\). If necessary, swap $A$ and $B$ so that $P_{A,k}=0$. 

Assume now that $P_A=P_B$. For condition~4.2.1, apply positional scaling by -1 and swap  A,B. For condition~4.2.2, apply positional scaling by -1, swap A,B, reverse both A,B and conjugate reverse A and B.

Finally, let \(k\) be the first index such that \(P_{B,k}=1\).
Reverse both sequences and then conjugate reverse both sequences changes only the signs of their imaginary components while leaving all \(P\)-bits unchanged, it preserves all the previous normalization.
\end{proof}

\section{Exhaustive-search algorithm}\label{sec:algorithm}

We now describe the proposed exhaustive search algorithm for complex Golay pairs. The search separates the real and imaginary structural choices, encoded by $P_A$ and $P_B$, from sign choices, encoded by $Q_A$ and $Q_B$. 

\subsection{Enumerate $P_A$ and $P_B$}
\begin{table}[htbp]
    \centering
    \caption{The number of PA and PB after each filter}
    \label{table:1}
    \begin{tabular}{r|rrrrr}
        \toprule
        n & $\#1$ & $\#2$ & $\#3$ & $\#2/\#1$ & $\#3/\#2$ \\
        \midrule
4  & 3            & 2         & 2         & 0.666667 & 1.000000 \\
5  & 15           & 2         & 2         & 0.133333 & 1.000000 \\
6  & 19           & 12        & 9         & 0.631579 & 0.750000 \\
7  & 87           & 8         & 8         & 0.091954 & 1.000000 \\
8  & 66           & 28        & 22        & 0.424242 & 0.785714 \\
9  & 570          & 14        & 14        & 0.024561 & 1.000000 \\
10 & 676          & 172       & 72        & 0.254438 & 0.418605 \\
11 & 4068         & 112       & 92        & 0.027532 & 0.821429 \\
12 & 2568         & 376       & 210       & 0.146417 & 0.558511 \\
13 & 30600        & 464       & 324       & 0.015163 & 0.698276 \\
14 & 35344        & 2640      & 571       & 0.074694 & 0.216288 \\
15 & 237072       & 640       & 484       & 0.002700 & 0.756250 \\
16 & 139296       & 9632      & 2252      & 0.069148 & 0.233804 \\
17 & 1865760      & 6304      & 4160      & 0.003379 & 0.659898 \\
18 & 2138176      & 63040     & 13654     & 0.029483 & 0.216593 \\
19 & 14803008     & 28672     & 18800     & 0.001937 & 0.655692 \\
20 & 8519808      & 101504    & 19078     & 0.011914 & 0.187953 \\
21 & 117932160    & 49664     & 34400     & 0.000421 & 0.692655 \\
22 & 134873344    & 659712    & 36380     & 0.004891 & 0.055145 \\
23 & 941490432    & 459776    & 290464    & 0.000488 & 0.631751 \\
24 & 538968576    & 4481536   & 771904    & 0.008315 & 0.172241 \\
25 & 7524057600   & 1378816   & 857408    & 0.000183 & 0.621844 \\
26 & 8600421376   & 10519552  & 291482    & 0.001223 & 0.027709 \\
27 & 60161000448  & 3201024   & 2026592   & 0.000053 & 0.633107 \\
28 & 34393294848  & 27461632  & 1798516   & 0.000798 & 0.065492 \\
29 & 481162168320 & 29364224  & 18654592  & 0.000061 & 0.635283 \\
30 & 549923590144 & 550244352 & 112807823 & 0.001001 & 0.205014 \\
        31& & 106708992     & 67123392 &&0.629032\\
        32& & 1142431744     & 51653694&&0.045214 \\
        33& & 213573632     & 134709280&&0.630739 \\
        35& & 1626267648     & 1044360960&&0.642183 \\
        \bottomrule
    \end{tabular}
\end{table}

We encode each of $P_A$ and $P_B$ as an $n$-bit unsigned integer. The structural enumeration applies the normalization in
\Cref{cor:odd-length-normalization} for odd $n$ and
\Cref{cor:even-length-normalization} for even $n$, together
with the parity condition in \Cref{cor:structure-parity}.
The enumeration proceeds in three stages.

\begin{enumerate}
    \item
    We enumerate normalized pairs $(P_A,P_B)$ satisfying the structural
    parity condition. The entries of $P_A$ are chosen in reflected pairs
    $(P_{A,t},P_{A,n-1-t})$. For even $n$, the endpoint normalization
    fixes $P_{A,0}=P_{A,n-1}=0$. The remaining choices are generated in
    increasing order of $t$.In the implementation, a Boolean flag records whether the chosen
    entries of $P_A$ remain symmetric about the midpoint. For the
    first asymmetric pair, $P_{A,t}$ is normalized to 0. The location of the
    first asymmetric pair is also recorded, since the corresponding
    condition on $P_B$ must be imposed there.

    Once $P_A$ is fixed, \Cref{cor:structure-parity} determines one half of
    $P_B$ from the other half. Thus, only $(P_{B,0},P_{B,1},...,P_{B,n/2-1})$
    needs to be enumerated. The endpoint normalization
    fixes $P_{B,0}=0$. When $P_A$ is asymmetric, we also normalize $P_{B,t}=0$ at the recorded position. We impose $P_B\geq P_A$ to avoid enumerating both orders of the
    sequence pair.

    For odd $n$, we use the corresponding odd-length normalization.
    In particular, the structural enumeration fixes
    \(
    P_{A,0}=P_{A,1}=P_{B,0}=0,
    \)
    together with the midpoint condition in
    \Cref{cor:odd-length-normalization}.

    \item
    Each generated pair $(P_A,P_B)$ is tested using the pairwise parity
    condition in \Cref{thm:pairwise-parity}. For
    $1\leq k\leq\lfloor(n-1)/2\rfloor$, we compute
    $\#_{\mathrm{re}}(S(k))$ and $\#_{\mathrm{re}}(S(n-k))$ from
    \Cref{prop:real-imag-counts}, using the bit masks defined
    there. The candidate is rejected if
    \[
    \frac{\#_{\mathrm{re}}(S(k))}{2}
    \not\equiv
    \frac{\#_{\mathrm{re}}(S(n-k))}{2}
    \pmod 2
    \]
    for any such $k$. 

    \item
    For each surviving structural pair, we construct the linear system
    of \Cref{cor:f2-linear-system} and perform Gaussian
    elimination over $\mathbb F_2$. Inconsistent systems are rejected.
    The coefficient masks and constant terms are computed from
    $(P_A,P_B)$ using
    \Cref{eq:imaginary-coefficient-masks,eq:real-coefficient-masks,eq:imaginary-constant-term,eq:real-constant-term}.

    The normalization conditions reduce the number of sign variables.
    For odd $n$, the conditions
    $Q_{A,0}=Q_{A,1}=Q_{B,0}=0$ leave $2n-3$ unknowns:
    \[
    Q_{A,2},\ldots,Q_{A,n-1},
    \qquad
    Q_{B,1},\ldots,Q_{B,n-1}.
    \]
    The linear system has $2n-2$ equations, one real-part equation and
    one imaginary-part equation for each shift $k=1,\ldots,n-1$.

    For even $n$, the normalization gives
    \[
    Q_{A,0}=Q_{A,n-1}=Q_{B,0}=0,
    \qquad Q_{B,n-1}=1.
    \]
    The Golay equation at shift $n-1$ is then satisfied by this
    normalization. Removing the two equations at that shift leaves
    $2n-4$ equations in the $2n-4$ unknowns
    \[
    Q_{A,1},\ldots,Q_{A,n-2},
    \qquad
    Q_{B,1},\ldots,Q_{B,n-2}.
    \]

    In the full-variable representation, equation $r$ is stored as the
    $(2n+1)$-bit integer
    \[
    E(r)=
    \bigl(c_A(r)\ll(n+1)\bigr)
    \;|\;
    \bigl(c_B(r)\ll1\bigr)
    \;|\;
    c_t(r),
    \]
    where $c_A(r)$ and $c_B(r)$ are coefficient masks and
    $c_t(r)$ is the constant bit. The least significant bit stores the
    constant term. 

    Gaussian elimination is performed using bitwise XOR operations. A
    row with zero coefficient bits and constant bit equal to $1$ proves
    inconsistency. For each consistent system, we record the rank of the augmented matrix and its pivot columns.The free variables are the variables whose columns do not contain pivots after elimination.

    We also impose the additional normalization that, if $k$ is the
    first index such that $P_{B,k}=1$, then $Q_{B,k}=0$. After this
    normalization, a consistent system of augmented-matrix rank $r$
    has $2n-4-r$ free variables for odd $n$ and $2n-5-r$ free variables
    for even $n$.
\end{enumerate}

We use $\#1$, $\#2$, and $\#3$ to denote the numbers of
structural pairs after stages 1, 2, and 3, respectively. The result is shown in \Cref{table:1}, $\#1$ is not recorded for $n\ge31$ because they are too large. The ratio in \Cref{table:1} indicate the effectiveness of the filtering stages.

\begin{table}[htbp][H]
    \centering
    \caption{Number of the consistent systems by augmented-matrix rank for $24\leq n\leq33$}
    \label{table:2}
    \begin{tabular}{r|rrrrrrrrrr}
        \toprule
        & 24 & 25 & 26 & 27 & 28 & 29 & 30 & 31 & 32 & 33 \\
        \midrule
11 & 2048 & 0 & 0 & 0 & 0 & 0 & 0 & 0 & 0 & 0 \\
12 & 0 & 0 & 4096 & 0 & 0 & 0 & 0 & 0 & 0 & 0 \\
13 & 0 & 0 & 0 & 0 & 8192 & 0 & 0 & 0 & 0 & 0 \\
14 & 0 & 0 & 0 & 0 & 0 & 0 & 16384 & 0 & 0 & 0 \\
15 & 0 & 0 & 0 & 0 & 0 & 0 & 0 & 0 & 32768 & 0 \\
16 & 0 & 0 & 0 & 0 & 0 & 0 & 0 & 0 & 0 & 0 \\
17 & 0 & 0 & 0 & 0 & 0 & 0 & 0 & 0 & 0 & 0 \\
18 & 0 & 0 & 0 & 0 & 0 & 0 & 0 & 0 & 0 & 0 \\
19 & 6368 & 0 & 0 & 0 & 0 & 0 & 0 & 0 & 0 & 0 \\
20 & 8516 & 0 & 0 & 0 & 0 & 0 & 0 & 0 & 0 & 0 \\
21 & 20832 & 0 & 0 & 0 & 0 & 0 & 0 & 0 & 0 & 0 \\
22 & 138852 & 0 & 0 & 0 & 0 & 0 & 0 & 0 & 0 & 0 \\
23 & 4304 & 0 & 0 & 0 & 0 & 0 & 0 & 0 & 0 & 0 \\
24 & 15024 & 1024 & 258496 & 0 & 0 & 0 & 33856 & 0 & 0 & 0 \\
25 & 35912 & 0 & 48 & 0 & 91064 & 0 & 0 & 0 & 32840 & 0 \\
26 & 71632 & 0 & 398 & 2048 & 857308 & 0 & 117128 & 0 & 16400 & 0 \\
27 & 111680 & 0 & 2356 & 0 & 2100 & 0 & 83688 & 0 & 118016 & 0 \\
28 & 170240 & 0 & 11496 & 0 & 724 & 4096 & 4108375 & 0 & 16416 & 0 \\
29 & 161408 & 32 & 14592 & 0 & 9672 & 0 & 9536 & 0 & 789736 & 0 \\
30 & 25088 & 2080 & 0 & 0 & 53520 & 0 & 51844 & 8192 & 8504182 & 0 \\
31 & 0 & 3328 & 0 & 0 & 78016 & 0 & 191116 & 0 & 30400 & 0 \\
32 & 0 & 29696 & 0 & 2080 & 56000 & 0 & 573960 & 0 & 61240 & 16384 \\
33 & 0 & 177664 & 0 & 3392 & 278400 & 0 & 1411280 & 0 & 234656 & 0 \\
34 & 0 & 446976 & 0 & 9472 & 363520 & 0 & 2902368 & 0 & 510096 & 0 \\
35 & 0 & 196608 & 0 & 65536 & 0 & 10240 & 5563264 & 0 & 1182528 & 0 \\
36 & 0 & 0 & 0 & 398848 & 0 & 14976 & 10940544 & 0 & 2481408 & 0 \\
37 & 0 & 0 & 0 & 1063936 & 0 & 105215 & 20444160 & 10688 & 3902720 & 32 \\
38 & 0 & 0 & 0 & 481280 & 0 & 568279 & 22874112 & 33792 & 6577152 & 0 \\
39 & 0 & 0 & 0 & 0 & 0 & 3611932 & 25408512 & 75520 & 9804288 & 0 \\
40 & 0 & 0 & 0 & 0 & 0 & 9808456 & 15075328 & 291840 & 11853824 & 32768 \\
41 & 0 & 0 & 0 & 0 & 0 & 4510158 & 3002368 & 2220032 & 5505024 & 27648 \\
42 & 0 & 0 & 0 & 0 & 0 & 0 & 0 & 13123584 & 0 & 89088 \\
43 & 0 & 0 & 0 & 0 & 0 & 0 & 0 & 35696640 & 0 & 565248 \\
44 & 0 & 0 & 0 & 0 & 0 & 0 & 0 & 15663104 & 0 & 4356096 \\
45 & 0 & 0 & 0 & 0 & 0 & 0 & 0 & 0 & 0 & 26050560 \\
46 & 0 & 0 & 0 & 0 & 0 & 0 & 0 & 0 & 0 & 71966720 \\
47 & 0 & 0 & 0 & 0 & 0 & 0 & 0 & 0 & 0 & 31604736 \\
        \bottomrule
    \end{tabular}
\end{table}

Table~\ref{table:2} reports the distribution of consistent systems by
augmented-matrix rank for $24\leq n\leq33$. The observed ranks for odd lengths are generally higher than those for
nearby even lengths. Consequently, direct enumeration of all solutions
of the linear system is generally faster for odd lengths than for even
lengths.

\subsection{Enumerate combinations of QA and QB}
In view of the rank data, we use different procedures for odd and even
lengths. For odd $n$, we enumerate the solutions of the linear system
and verify each solution using \Cref{thm:binary-characterization}. For
even $n$, we use a backtracking procedure. This allows us to apply the
even-length normalization in \Cref{cor:even-length-normalization}
during the search and to reject partial assignments as soon as they
cannot satisfy the binary conditions in \Cref{thm:binary-characterization}.
\begin{enumerate}
\item
\textbf{Odd $n$.}
For each consistent system, we enumerate the assignments to its free variables using submask enumeration. We then recover the pivot variables by back-substitution. Each resulting pair $(Q_A,Q_B)$ is tested against the binary conditions in \Cref{thm:binary-characterization}, using \Cref{eq:binary-imaginary-condition,eq:binary-real-condition} for every shift $k=1,\ldots,n-1$. Candidates that fail any condition are discarded; candidates that satisfy all conditions are retained.

\item
\textbf{Even $n$.}
    Directly enumerating every solution of the linear system can be
    inefficient for even lengths, because such systems can have many
    free variables. We therefore use backtracking. At stage
    $k=1,2,\ldots,n/2-1$, we assign
    \[
    Q_{A,k},\quad Q_{B,k},\quad
    Q_{A,n-1-k},\quad Q_{B,n-1-k},
    \]
    in increasing order of $k$. The exact-product-sign condition in
    \Cref{thm:exact-product-sign} restricts these four bits to eight
    possible assignments. For each assignment, we test
    \Cref{eq:binary-imaginary-condition,eq:binary-real-condition} at
    shift $n-1-k$. A partial assignment that cannot satisfy the
    applicable conditions is discarded immediately.

    Once the assignments have been completed, we test the remaining
    shifts $k=1,2,\ldots,n/2-1$ using
    \Cref{eq:binary-imaginary-condition,eq:binary-real-condition}.
    The backtracking procedure also applies the even-length
    normalization conditions as soon as the relevant entries have
    been assigned. Every retained assignment therefore satisfies all
    binary conditions in \Cref{thm:binary-characterization}.
\end{enumerate}

\section{Results and discussion}\label{Results}
\begin{table}[ht]
 \centering
 \caption{The number of complex Golay pairs in lengths $n\le33$ and 35. The table
 counts the number of individual sequences, the number of pairs, and the
 number of pairs up to equivalence.}
 \label{tab:complex-golay-pairs}
 \begin{tabular}{@{}rrrr@{\qquad}rrrr@{}}
   \toprule
   $n$ & $|\Omega_{\mathrm{seqs}}|$
       & $|\Omega_{\mathrm{pairs}}|$
       & $|\Omega_{\mathrm{inequiv}}|$
   &
   $n$ & $|\Omega_{\mathrm{seqs}}|$
       & $|\Omega_{\mathrm{pairs}}|$
       & $|\Omega_{\mathrm{inequiv}}|$ \\
   \midrule
    1 &     4 &     16 &    1 & 18 &  3072 &   24576 &   24 \\
    2 &    16 &     64 &    1 & 19 &     0 &       0 &    0 \\
    3 &    16 &    128 &    1 & 20 & 26880 &  215040 &  340 \\
    4 &    64 &    512 &    2 & 21 &     0 &       0 &    0 \\
    5 &    64 &    512 &    1 & 22 &  1024 &    8192 &   12 \\
    6 &   256 &   2048 &    3 & 23 &     0 &       0 &    0 \\
    7 &     0 &      0 &    0 & 24 & 98304 &  786432 & 1056 \\
    8 &   768 &   6656 &   17 & 25 &     0 &       0 &    0 \\
    9 &     0 &      0 &    0 & 26 &  1280 &   10240 &   16 \\
   10 &  1536 &  12288 &   20 & 27 &     0 &       0 &    0 \\
   11 &    64 &    512 &    1 & 28 &     0 &       0 &    0 \\
   12 &  4608 &  36864 &   52 & 29 &     0 &       0 &    0 \\
   13 &    64 &    512 &    1 & 30 & 40960 &  327680 &  320 \\
   14 &     0 &      0 &    0 & 31 &     0 &       0 &    0 \\
   15 &     0 &      0 &    0 & 32 &264192 & 2113536 & 3376 \\
   16 & 13312 & 106496 &  204 & 33 &     0 &       0 &    0 \\
   17 &     0 &      0 &    0 & 35 &     0 &       0 &    0 \\
   \bottomrule
 \end{tabular}
\end{table}

We perform an exhaustive search for complex Golay pairs of lengths $n\leq 33$ and 35. The search enumerated normalized pairs and then applied the equivalence operations to recover the corresponding sequences and pairs.  Table~\ref{tab:complex-golay-pairs} reports the
number of individual sequences, the number of pairs, and the number of
in-equivalent pairs for each length.

For lengths $n\le 28$, our results agree with those reported by
\cite{Fiedler2013} and ~\cite{Bright2021}. The
results for lengths $29$--$33$ and $35$ extend the previously reported
computations. In particular, we find $320$ inequivalent complex Golay
pairs of length $30$ and $3376$ of length $32$. Under the equivalence
operations used in our enumeration, these give $40960$ and
$264192$ individual sequences, respectively, and $327680$ and
$2113536$ pairs, respectively. The search finds no complex Golay
pairs of lengths $29$, $31$, $33$, or $35$.

Table~\ref{tab:time} compares the computation times reported for the
method presented at ISSAC 2018~\cite{Bright2018} and JSC 2021~\cite{Bright2021} with those of the present method. Our searches were run on two AMD EPYC 9754 processors, each with 128 cores.
For each complete search, we measured the elapsed time and report the
corresponding total CPU time, calculated as the elapsed time multiplied
by 256. For example, a run taking 10 hours on 256 cores is reported as
2560 CPU hours. Since the earlier computations were performed on
different hardware, these figures do not provide a controlled
performance comparison. They do, however, indicate the range of
lengths searched by each method. The observed running times suggest
that our method is particularly effective for odd lengths. The code
and the results for the inequivalent complex Golay pairs are available
on GitHub.

Table~\ref{tab:time} compares the computation times reported for the
method presented at ISSAC 2018~\cite{Bright2018} and the method of
Bright et al.~\cite{Bright2021} with those of the present method. Our
searches were running on two AMD EPYC 9754 processors,
each with 128 cores. We measured the elapsed time for each complete
run and report the corresponding total CPU time, calculated as the
elapsed time multiplied by 256. Thus, for example, a run taking
10 hours of elapsed time on 256 CPUs is reported as 2560 CPU hours.
The earlier computations were performed on different hardware, so the
times are not a controlled benchmark. However,they indicate the
range of lengths that our implementation was able to search. In
particular, the observed running times show that the proposed method
is especially effective for odd lengths. Our code as well as the results of inequivalent complex Golay pairs are available on github. 

\begin{table}[ht]
    \centering
    \caption{A comparison between the previous works of \cite{Bright2018}, \cite{Bright2021} and this work. The times
    measure the total amount of computation time that was used to run a
    complete search in lengths $17 \leq n \leq 33$ and n=35}
    \label{tab:time}
    \begin{tabular}{cccc}
        \toprule
        & \multicolumn{3}{c}{Total CPU Time in hours} \\
        \cmidrule(lr){3-3}
        & \cite{Bright2018} & \cite{Bright2021} &This paper \\
        \midrule
        17 & 0.07   & 0.00 &0.00\\
        18 & 0.27   & 0.02 &0.01\\
        19 & 0.26   & 0.02 &0.01\\
        20 & 0.80   & 0.12 &0.02\\
        21 & 3.86   & 0.84 &0.01\\
        22 & 10.77  & 1.03 &0.26\\
        23 & 45.18  & 4.87 &0.11\\
        24 & 86.97  & 8.34 &1.21\\
        25 & 702.39 & 99.26 &0.36\\
        26 & --     & 239.21 &13.77\\
        27 & --     & 3305.24 &2.28\\
        28 & --     & 2569.29 &101.60\\
        29 & --     & -- &36.22\\
        30 & --     & -- &1918.58\\
        31 & --     & -- &213.07\\
        32 & --     & -- &15235.34\\
        33 & --     & -- &2216.95\\
        35 & --     & -- &20039.02\\
        \bottomrule
    \end{tabular}
\end{table}

\bibliographystyle{cas-model2-names}

\bibliography{cas-refs}



\end{document}